\documentclass[12pt,reqno]{amsart}

\usepackage{amsfonts}
\usepackage{amsmath}
\usepackage{amssymb}
\usepackage{amsthm}
\usepackage{bm}
\usepackage{enumerate} 
\usepackage{hyperref}
\usepackage{cite}
\usepackage[margin=1.2in]{geometry}
\usepackage{mathrsfs} 
\usepackage{graphicx} 
\usepackage{tikz-cd}

\usepackage{xcolor}

\theoremstyle{plain}
\newtheorem{theorem}{Theorem}

\newtheorem{proposition}[theorem]{Proposition}

\theoremstyle{definition}

\newcommand\N{\mathbb{N}}

\newcommand\R{\mathbb{R}}
\newcommand\C{\mathbb{C}}

\DeclareMathOperator\Tr{Tr}

\begin{document}

\title[A negative answer to the completeness problem]{A negative answer to Grothendieck's completeness problem for regular $(LB)$-spaces}

\author[L. Neyt]{Lenny Neyt}
\address{University of Vienna\\ Faculty of Mathematics\\ Oskar-Morgenstern-Platz 1 \\ 1090 Wien\\ Austria}
\thanks{The research of L. Neyt was funded in whole by the Austrian Science Fund (FWF) 10.55776/ESP8128624. For open access purposes, the author has applied a CC BY public copyright license to any author-accepted manuscript version arising from this submission.}
\email{lenny.neyt@univie.ac.at}


\begin{abstract}
We construct a regular $(LB)$-space that is not sequentially complete.
This answers in the negative Grothendieck's question whether every regular $(LF)$-space is complete.
\end{abstract}

\maketitle

\section{Introduction and main result}
\label{sec:Intro}

Countable inductive limits of locally convex spaces over $\mathbb{K} \in \{\R, \C\}$ are a key construction in functional analysis. 
Many natural spaces in analysis consist of functions or distributions satisfying certain support, growth, or regularity conditions, where the parameters governing these conditions may vary from one element to another. 
When the steps are Fr\'echet spaces, the resulting inductive limit is called an $(LF)$-space.
In the special case of Banach steps, it is called an $(LB)$-space.
Classic examples are the spaces of compactly supported continuous or smooth functions, entire functions of exponential type, or germs of holomorphic functions.

The first appearances of $(LF)$- and $(LB)$-spaces go back to the work of K\"othe \cite{K-Kothe1, K-Kothe2} and Dieudonn\'e and Schwartz \cite{D-S-DualFLF}.
But arguably, it was Grothendieck who made the most significant contributions to the theory in \cite{G-FDF, G-ProdTensTopNucl}.
Since these classical works, our understanding of such spaces has greatly expanded; see, for instance, the monographs \cite{B-IntroIndLim, B-PC-BarrelledLCS, M-V-IntroFuncAn, W-DerivFunctFuncAn}.
We also refer to \cite{B-W-ExactSeqRegLF, D-N-ExtLB, H-K-vR-W-LeftHeart, K-N-W-BornLB, W-HomApproachRegLB} for some more recent contributions to the theory.

Still, understanding which topological properties are preserved under inductive limits remains a fundamental problem in the theory of locally convex spaces.
In contrast to projective limits, inductive limits of complete locally convex spaces need not be complete, even in the case of $(LB)$-spaces.
See K\"othe \cite{K-Kothe2} for an example.
Moreover, Grothendieck pointed out in \cite[Chapitre I, p.~12--13]{G-ProdTensTopNucl} that this very example also illustrates that a bounded set of an inductive limit need not be contained or bounded in some step.
The converse, however, is always true.

In this article, we will write $E = \varinjlim_{n \in \N} E_n$ when $E = \bigcup_{n \in \N} E_n$ is an $(LF)$-space of Fr\'echet spaces $E_n$ such that $E_1 \hookrightarrow E_2 \hookrightarrow \cdots$ forms a chain of continuous inclusion mappings.
Then, an $(LF)$-space $E = \varinjlim_{n \in \N} E_n$ is called \emph{regular} if any bounded subset $B \subseteq E$ is already contained in some $E_n$ and bounded there.
By Grothendieck's factorization theorem \cite[Chapitre I, Th\'eor\`eme A, p.~16]{G-ProdTensTopNucl}, any complete $(LF)$-space is regular.
Actually, it already suffices for the $(LF)$-space to be sequentially complete for this conclusion to hold \cite[Corollary 4, p.~77]{B-IntroIndLim}.
The converse question now becomes particularly interesting: 
	\[ \text{\emph{Is a regular $(LF)$-space always (sequentially) complete?}} \]

This central question in functional analysis already goes back to the 1950s.
In \cite[Chapitre II, question non r\'esolue no. 9, p.~137]{G-ProdTensTopNucl}, Grothendieck asked whether a quasi-complete $(LF)$-space is always complete.
This, in fact, is always the case for $(LB)$-spaces \cite[Proposition 6, p.~78]{B-IntroIndLim}.
In more recent literature, Grothendieck's question is generally extended to the one above, whether regularity implies completeness.
See, for example, \cite[Problem 1, p.~78]{B-IntroIndLim} and \cite[Problem 13.8.6, p.~478]{B-PC-BarrelledLCS}.

An affirmative answer to Grothendieck's completeness problem for $(LB)$-spaces would imply several consequences. 
Most notably, the completion of any $(LB)$-space would again be an $(LB)$-space; see, for example, \cite[Lemma 4.3]{W-HomApproachRegLB}.
Interestingly, this is not the case for general $(LF)$-spaces \cite[Theorem 1]{B-W-ExactSeqRegLF}.
On the other hand, Wegner \cite{W-HomApproachRegLB} showed that when the answer is negative---as is the case by Theorem \ref{t:MainThm} below---the regular and complete $(LB)$-spaces still share the same relative homological algebra within the category of all $(LB)$-spaces.  

Strict $(LF)$-spaces are complete \cite[Corollaire p.~87]{D-S-DualFLF}.
Completeness also holds when the linking maps $E_n \hookrightarrow E_{n+1}$ are weakly compact \cite[Theorem 4(a), p.~61]{B-IntroIndLim}.
In particular, this is true when each $E_n$ is a reflexive Banach space.
More sufficient conditions for completeness can be found in \cite[Theorem 2.7 and Corollary 2.8]{W-AcyclicIndSpecFSp}.
Otherwise, for two types of $(LF)$-spaces, Grothendieck's completeness problem has a positive answer.
One is when each step is a Fr\'echet-Montel space, as shown by Wengenroth \cite[Theorem 3.3]{W-AcyclicIndSpecFSp}.
The second case is for the class of so-called Moscatelli-type $(LB)$-spaces; see the work of Bonet, Dierolf, and Kuß \cite{B-D-LBMosc, D-K-ComplLBSpMosc}.
We must also mention that in the past, several papers were published presenting both positive and negative answers to Grothendieck's completeness problem.
All of these, however, contain significant gaps; see the review of Bonet \cite{B-Review} for a thorough overview.

In this paper, we will show that, in general, Grothendieck's completeness problem for regular $(LF)$-spaces is false.
In fact, it is already false for $(LB)$-spaces and sequential completeness.
We will show the following result in Section \ref{sec:Counterexample}.
We remark that in their very recent independent preprint \cite{A-B-F-P-W-W-NonCompleteRegLB}, Albanese, Bonet, Frerick, Peris, Wegner, and Wengenroth provide alternative constructions of regular $(LB)$-spaces that are not sequentially complete, using a seemingly entirely different approach.

\begin{theorem}
\label{t:MainThm}
There exists a regular $(LB)$-space $E$ over $\mathbb{K}$ that is not sequentially complete and whose steps are all linearly isometric to $\ell^1(\N)$.
\end{theorem}

It now becomes interesting to determine exactly which $(LB)$- or $(LF)$-spaces are regular but not (sequentially) complete.
Also, another intriguing question is for which types of Banach spaces $X$ we can find an $(LB)$-space $E = \varinjlim_{n \in \N} E_n$ such that each $E_n$ is isomorphic to $X$, and $E$ is regular but (sequentially) incomplete.
By our previous observations, this cannot be the case when $X$ is reflexive.

\subsection*{AI disclosure}
The author constructed an initial, more convoluted example using a similar strategy as written in Section \ref{sec:Idea}.
Then, using OpenAI's ChatGPT (Model 6.3 Astra Medium), the author was able to arrive at the more elegant example as demonstrated in Section \ref{sec:Construct}.
The entire text was written by the author, who takes full responsibility for its content.

\section{The counterexample}
\label{sec:Counterexample}

\subsection{The idea} \label{sec:Idea}
We give the main idea behind our construction of the $(LB)$-space $E$ in Theorem \ref{t:MainThm}.
We will work with Banach steps $E_n$ with norm $\|\cdot\|_n$ consisting of summable sequences.
However, we cannot merely use weighted $\ell^1$-norms with canonical inclusions over a fixed index set, as such inductive limits are always complete \cite[Theorem 2.3]{B-M-S-KotheSetsSeqSp}.
To combat this, we propose to extend the sequences in $\ell^1(\N) = \{ c \in \mathbb{K}^\N \mid \sum_{i \in \N} |c_i| < \infty\}$, which we will call the \emph{diagonal}, with two additional parameters $j > i$ and $\alpha$, and let the corresponding coefficients $c_{ij}^\alpha$ influence the diagonal.
We will thus work over the index set
		\[ I = \N \sqcup \{ (i, j, \alpha) \in \N^3 \mid i < j \} . \]
The influence from the off-diagonal coefficients on the diagonal will be governed by linear operators $\Psi_n$, defined on suitable subspaces of $\mathbb{K}^I$, that leave the coefficients off the diagonal invariant. 
Our steps will thus take the form $E_n = \Psi_n^{-1}(\ell^1(I, w_n))$ for certain weights $w_n$ that are $1$ on the diagonal.
That is, the norm on $E_n$ becomes
	\[ \|c\|_n = \sum_{i \in \N} |(\Psi_n(c))_i| + \sum_{\alpha \in \N} \sum_{i < j} w_n((i, j, \alpha)) |c_{ij}^\alpha| . \]
In particular, each $E_n$ will be isomorphic to $\ell^1(\N)$.
We write $e_i$ for the unit vectors on the diagonal and $e_{i j}^\alpha$ for those off the diagonal, which will be contained in each step.
By choosing the $\Psi_n$ and $w_n$ correctly, we aim to:
	\begin{itemize}
		\item Let the projection mappings
			\begin{equation}
				\label{eq:ProjMap}
				c \mapsto c_i \qquad \text{and} \qquad c \mapsto c_{ij}^\alpha , \qquad (i, j, \alpha) \in I ,
			\end{equation}
		be continuous on $E$.
		Thus the influence of the off-diagonal coefficients on each fixed diagonal coefficient remains uniformly controlled within each step.
		\item Let the trace operator on $c_{00}(I)$, the space of all finitely supported sequences on $I$, 
			\begin{equation}
				\label{eq:TrMap} 
				c \mapsto \Tr(c) := \sum_{k \in \N} c_k 
			\end{equation}
		extend uniquely to a continuous map on $E$.
		This will be achieved by requiring $\Tr \circ \Psi_n = \Tr$ for any $n \in \N$.
		\item Have it so that, for $i < j$ and $n \in \N$,
			\begin{equation} 
				\label{eq:eijalphaApprox}
				\lim_{i \to \infty} \|e_i - e_j - e_{ij}^n\|_n = 0
				\quad \text{and} \quad
				\lim_{\alpha \to \infty} \|e_{ij}^\alpha\|_n = 0 .
			\end{equation}
		Meaning that $e_{ij}^n$ is a good approximation of $e_i - e_j$ in $E_n$, but these approximations in the consecutive steps become arbitrarily small in $E_n$.
	\end{itemize}
Then we consider the sequence $(e_i)_{i \in \N}$.
If this sequence were to have a limit $l$, by the continuity of \eqref{eq:ProjMap} it would have to be zero.
But, as $\Tr(e_i) = 1$ for all $i \in \N$, also $\Tr(l) = 1$. 
These two facts cannot both be true, so this limit $l$ does not exist.

However, for any continuous seminorm $p$ on $E$ and $n \in \N$, there exists a $C_{p, n} > 0$ such that $p(c) \leq C_{p, n} \|c\|_n$ for all $c \in E_n$.
Then, for $i < j$ and $\alpha \in \N$,
	\[ p(e_i - e_j) \leq p(e_{i} - e_j - e_{ij}^\alpha) + p(e_{ij}^\alpha) \leq C_{p, \alpha} \|e_i - e_j - e_{ij}^\alpha\|_\alpha + C_{p, 1} \|e_{ij}^\alpha\|_1 . \]
Using \eqref{eq:eijalphaApprox}, by first choosing $\alpha$ to be large enough and then $i$, we see that $p(e_i - e_j) \to 0$ for $i < j$ when $i \to \infty$.
So, $(e_i)_{i \in \N}$ is in fact a Cauchy sequence in $E$.
Therefore $E$ cannot be sequentially complete.

To prove that $E$ is regular, we make explicit use of the steps being isomorphic to weighted $\ell^1$-spaces.
In particular, we exploit the fact that, for any $n \in \N$ and $c \in E$,
	\[ c \in E_n \quad \Longleftrightarrow \quad \sup_{N \in \N} p_{n, N}(c) < \infty , \]
where
	\begin{equation}
		\label{eq:SmallerSeminorm} 
		p_{n, N}(c) := \sum_{i \leq N} |(\Psi_n(c))_i| + \sum_{\alpha = 1}^N \sum_{i < j \leq N} w_n((i, j, \alpha)) |c_{ij}^\alpha| , \qquad N \in \N . 
	\end{equation}
Note that $\|c\|_n = \sup_{N \in \N} p_{n, N}(c)$ whenever $c \in E_n$.
By the continuity of the coordinate maps \eqref{eq:ProjMap}, each $p_{n, N}$ defines a seminorm on $E$.
Then any $B \subseteq E$ that is not boundedly contained in some $E_n$ must satisfy:
	\begin{equation}
		\label{eq:StepwizeUnbounded} 
		\sup_{c \in B} \sup_{N \in \N} p_{n, N}(c) = \infty , \qquad n \in \N . 
	\end{equation}
Indeed, either there is some $c \in B$ not contained in $E_n$ and for this single element we have $\sup_{N \in \N} p_{n, N}(c) = \infty$.
Or, $B$ is contained but not bounded in $E_n$, and then $\sup_{c \in B} \sup_{N \in \N} p_{n, N}(c) = \sup_{c \in B} \|c\|_n = \infty$.
For such a $B \subseteq E$, using \eqref{eq:StepwizeUnbounded} and a diagonal argument, we may then construct a seminorm $p$ on $E$ for which $\sup_{c \in B} p(c) = \infty$, showing that $B$ cannot be bounded in $E$.
Therefore, our space $E$ must be regular.

\subsection{The construction} \label{sec:Construct}
We define the operators by
	\[ \Psi_n(c) = c + \sum_{\alpha = 1}^n \sum_{i < j} c_{ij}^\alpha (e_i - e_j) ,  \qquad n \in \N . \]
Thus each $\Psi_n$ leaves the coordinates off the diagonal invariant, while it alters the diagonal up to $\alpha = n$ using the off-diagonal coordinates.
Therefore, each $\Psi_n$ is injective where it is defined.

We now introduce our $(LB)$-space.
We first consider its steps.
For each $n \in \N$ we let
	\[ E_n = \{ c \in \mathbb{K}^I \mid \Psi_n(c) \in \ell^1(I, w_n) \} , \]
with
	\[ \ell^1(I, w_n) = \left\{ c \in \mathbb{K}^I \mid \|c\|_{\ell^1(I, w_n)} = \sum_{i \in \N} |c_i| + \sum_{\alpha \in \N} \sum_{i < j} w_n((i, j, \alpha)) |c_{ij}^\alpha| < \infty \right\} , \]
where 
	\[
		w_n((i, j, \alpha))
		= 
		\begin{cases}
		1 / i , & \alpha \leq n , \\
		1 / \alpha , & \alpha > n .  
		\end{cases}
	\]
As clearly
	\[ \Psi^{-1}_n(c) = c - \sum_{\alpha = 1}^n \sum_{i < j} c^{\alpha}_{ij} (e_i - e_j) , \qquad c \in \ell^1(I, w_n) , \]
we see that $\Psi_n : E_n \to \ell^1(I, w_n)$ is a bijection.
Therefore, we may endow $E_n$ with the topology generated by the norm $\|c\|_n = \|\Psi_n(c)\|_{\ell^1(I, w_n)}$, turning it into a Banach space.

Let $n < m$.
On the one hand, note that $w_m((i, j, \alpha)) \leq m w_n((i, j, \alpha))$, so
	\[
		\|\Psi_n(c)\|_{\ell^1(I, w_m)}
		\leq
		m \|\Psi_n(c)\|_{\ell^1(I, w_n)} .
	\]
On the other hand,
	\begin{equation}
		\label{eq:Sm-Sn} 
		\Psi_m(c) - \Psi_n(c) = \sum_{\alpha = n + 1}^m \sum_{i < j} c_{i j}^\alpha (e_i - e_j) , \qquad c \in E_n , 
	\end{equation}
which lies solely on the diagonal.
There, we see
	\[ \sum_{k \in \N} |(\Psi_m(c) - \Psi_n(c))_k| \leq 2 \sum_{\alpha = n+1}^m \sum_{i < j} |c_{ij}^\alpha| \leq 2 m \|\Psi_n(c)\|_{\ell^1(I, w_n)} . \] 
Consequently, by the triangle inequality,
	\[
		\| \Psi_m(c) \|_{\ell^1(I, w_m)} \leq \| \Psi_n(c) \|_{\ell^1(I, w_m)} + \|\Psi_m(c) - \Psi_n(c)\|_{\ell^1(I, w_m)} \leq 3 m \|\Psi_n(c)\|_{\ell^1(I, w_n)} ,
	\]
so
	\begin{equation}
		\label{eq:Inclusion} 
		\|c\|_m \leq 3 m \|c\|_n , \qquad c \in E_n . 
	\end{equation}
Therefore, $E_1 \hookrightarrow E_2 \hookrightarrow E_3 \hookrightarrow \cdots$ forms a chain of continuous inclusions between Banach spaces.
We may define the $(LB)$-space
	\[ E = \varinjlim_{n \in \N} E_n . \]
	
The next two propositions show that Theorem \ref{t:MainThm} is true.
	
\begin{proposition}
$E$ is regular.
\end{proposition}

\begin{proof}
We first verify that each coordinate map in \eqref{eq:ProjMap} is continuous on $E$.
Note that for any $c \in E_n$ we have
	\[ |c_k| \leq \left| (\Psi_n(c))_k - \sum_{\alpha = 1}^n \sum_{j = k+1}^\infty c_{kj}^\alpha + \sum_{\alpha = 1}^n \sum_{i = 1}^{k-1} c^\alpha_{ik} \right| \leq 2 k \|c\|_n , \]
and
	\[ |c_{ij}^\alpha| = |(\Psi_n(c))_{ij}^\alpha| \leq \max\{i, \alpha\} \|c\|_n . \]
Therefore, each mapping in \eqref{eq:ProjMap} is continuous on every $E_n$, hence also on $E$.

Next, we claim that the projection mappings
	\begin{equation}
		\label{eq:SnDiagProj} 
		E \to \mathbb{K} , \quad c \mapsto (\Psi_n(c))_k , \qquad n, k \in \N ,
	\end{equation}
are continuous.
Indeed, for $c \in E_m$ with $m > n$, using \eqref{eq:Sm-Sn} coordinatewize, 
	\[ |(\Psi_n(c))_k| \leq |(\Psi_m(c))_k| + \left|\sum_{\alpha = n+1}^m \left( \sum_{j = k+1}^\infty c_{kj}^\alpha - \sum_{i = 1}^{k-1} c^\alpha_{ik} \right) \right| \leq 2 k \|c\|_m . \]
Therefore, the linear map \eqref{eq:SnDiagProj} is continuous on each $E_m$, $m > n$, and hence also on $E$.

We now consider the continuous seminorms $p_{n, N}$ as in \eqref{eq:SmallerSeminorm}.
Let $B \subseteq E$ be such that no $E_n$ contains it as a bounded set.
As explained in Section \ref{sec:Idea}, we have that \eqref{eq:StepwizeUnbounded} holds.
Thus, for each $n \in \N$ there exists a $c_n \in B$ and $N_n \in \N$ such that $p_{n, N_n}(c_n) \geq 3 n^2$.
Let us now define
	\[ p(c) = \sup_{n \in \N} \frac{p_{n, N_n}(c)}{3 n} , \qquad c \in E . \]
Note that when $c \in E_n$, by \eqref{eq:Inclusion},
	\[ \frac{p_{m, N_m}(c)}{3 m} \leq \frac{\|c\|_m}{3m} \leq \|c\|_n , \qquad m > n . \]
Therefore $p$ is a continuous seminorm on $E$.
But
	\[ p(c_n) \geq \frac{p_{n, N_n}(c_n)}{3 n} \geq n , \qquad n \in \N . \]
Hence
	\[ \sup_{c \in B} p(c) = \infty . \]
So $B$ is not bounded in $E$.
Consequently, any bounded set in $E$ must be contained and bounded in some $E_n$.
That is, $E$ is regular.
\end{proof}

\begin{proposition}
The sequence $(e_i)_{i \in \N}$ is Cauchy in $E$, but does not converge.
\end{proposition}

\begin{proof}
As explained in Section \ref{sec:Idea}, it suffices to show the continuity of \eqref{eq:ProjMap} on $E$, that \eqref {eq:TrMap} has a unique continuous extension to $E$, and that \eqref{eq:eijalphaApprox} holds.
We have already verified the first.
For the latter, by the definition of our norms, for any $i < j$ and $n < \alpha$ we have
	\[ \|e_i - e_j - e_{ij}^n\|_n = \frac{1}{i} \quad \text{and} \quad \|e_{ij}^\alpha\|_n = \frac{1}{\alpha} . \]
So \eqref{eq:eijalphaApprox} follows directly. 

We now prove that the trace map \eqref{eq:TrMap} on $c_{00}(I)$ extends uniquely to a continuous map on $E$.
As $\Tr(c) = \Tr(\Psi_n(c))$ for any $c \in c_{00}(I)$ and $n \in \N$, it follows that
	\[ |\Tr(c)| = |\Tr(\Psi_n(c))| \leq \|\Psi_n(c)\|_{\ell^1(I, w_n)} = \|c\|_n . \]
Since $c_{00}(I)$ is dense in $E_n$, we may extend $\Tr$ uniquely to a continuous linear operator on each $E_n$.
Therefore, this unique extension also defines a continuous linear operator on $E$.
\end{proof}

\end{document}